\documentclass[11pt]{article}
\usepackage[T1]{fontenc}
\usepackage{lmodern,microtype}
\usepackage[letterpaper,margin=1.04in]{geometry}
\usepackage{amsmath,amssymb,amsthm,mathtools,booktabs,array,enumitem}
\usepackage[hidelinks]{hyperref}
\usepackage{needspace}
\hypersetup{pdftitle={The growth and enumeration of triangular norms on finite chains},pdfauthor={Amir Saki and Usef Faghihi},pdfsubject={Finite-chain t-norms and distance monoids}}
\newtheorem{theorem}{Theorem}[section]
\newtheorem{lemma}[theorem]{Lemma}
\newtheorem{corollary}[theorem]{Corollary}
\newtheorem{proposition}[theorem]{Proposition}
\theoremstyle{definition}\newtheorem{example}[theorem]{Example}
\newcommand{\DM}{\operatorname{DM}}
\newcommand{\id}{\mathrm{id}}
\setlist{topsep=4pt,itemsep=3pt,parsep=0pt}
\allowdisplaybreaks[1]
\title{\bfseries The growth and enumeration of triangular norms\\ on finite chains}
\author{Amir Saki \and Usef Faghihi}
\date{\small Universit\'e du Qu\'ebec \`a Trois-Rivi\`eres, Trois-Rivi\`eres, Qu\'ebec, Canada}
\begin{document}
\maketitle
\begin{abstract}
Let \(a_n\) be the number of triangular norms on a chain with \(n\) elements. We prove that \(\log a_n=\Theta(n^2)\). For the lower bound, we construct tables in which every product of three elements below the identity is zero. The construction gives independent choices in a triangular part of the table. By reversing the order of the chain, we obtain finite distance monoids and disprove Conant's conjectured bound \(\DM(m)=O(m^m)\), where \(m\) is the number of positive elements. We use symmetric plane partitions to count all triangular norms with this vanishing property. We also give a recurrence that groups tables with the same extension data. Direct enumeration gives \(a_{15}=4{,}893{,}978{,}080\). Subsequent work used our extension lemma to compute \(a_{16}=83{,}970{,}089{,}829\) and the Archimedean counts for \(n=14,15,16\). We reproduced these counts. Subsequent work also used our formula to obtain a lower bound for the full class and proved a matching upper bound, giving \(\lim_{n\to\infty}n^{-2}\log a_n\approx 0.1070796073\).
\end{abstract}


\section{Introduction}
Triangular norms model conjunction on ordered sets of truth values. For each \(n\ge1\), let \(C_n=\{0,1,\ldots,n-1\}\) with its usual order, and let \(a_n\) be the number of triangular norms on \(C_n\). A triangular norm, or t-norm, on \(C_n\) is a binary operation that is associative, commutative and nondecreasing in each argument, with identity \(n-1\). These axioms define finite commutative totally ordered monoids whose identity is the greatest element. Such monoids are called negative in the ordered-monoid literature. For the theory of t-norms on finite chains, see \cite{discrete,mayor}.

A t-norm on \(C_n\) is determined by its multiplication table. For example, on \(C_3\), the only free entry is the product of 1 with itself. Its value is either 0 or 1, and both choices give a t-norm. Thus \(a_3=2\). De Baets and Mesiar \cite{debaets} computed the unrestricted counts through fourteen elements. Munar, Massanet and Ruiz-Aguilera \cite[Table~1]{card} reproduce these counts. Their last value is \(382{,}549{,}464\) for a chain with greatest element 13. Here \(n\) counts all elements of the chain.

Several related classes have exact counts or generation rules. Mayor and Torrens \cite{mayor} treat smooth discrete t-norms. Petr\'ik and Vetterlein \cite{arch-algorithm} give a generation algorithm for the Archimedean class. Munar, Massanet and Ruiz-Aguilera \cite[Table~2]{alternating} count symmetric nondecreasing tables with a greatest identity when associativity is omitted. That larger class gives an upper bound for \(a_n\). See \cite{survey} for a survey of finite-chain enumeration and \cite{asym} for asymptotic results on related classes.

Finite distance monoids give a second formulation of the same problem. Conant \cite[Conjecture~5.1.8]{conant} proposed three statements about their number \(\DM(m)\), where \(m\) counts the positive elements. Luo and Sheng \cite[Corollary~3.5]{luo} proved part (b) by enumerating the distance monoids of Archimedean complexity two. They showed that \(\DM(m)=\Omega(B^m)\) for every fixed \(B>0\). Part (c) proposed the upper bound \(\DM(m)=O(m^m)\). In Section~\ref{sec:growth}, we show that \(\log a_n=\Theta(n^2)\), which disproves part (c).

Section~\ref{sec:cubic} counts the t-norms for which every triple product below the identity is zero. The count follows from a bijection with families of symmetric plane partitions. For the unrestricted count, Petr\'ik and Vetterlein \cite{algorithm,rees} give stepwise constructions of finite negative totally ordered monoids. The smaller monoid in a Rees coextension is obtained by collapsing an ideal. In Sections~\ref{sec:insert} and~\ref{sec:state}, we use restriction to an initial segment below the identity and prove that tables with the same extension data can be counted together. Section~\ref{sec:computation} gives our enumeration through fifteen elements and describes Dilker's extension to sixteen elements \cite{dilker}. Section~\ref{sec:questions} discusses He's results on the growth rate, the density of associative tables and the size of the transition record \cite{he,he-density,he-transition}. Appendix~\ref{app:ie} gives an inclusion--exclusion formula. Appendix~\ref{app:cut} gives a computational check using Rees quotients.

\section{Growth of the unrestricted count}\label{sec:growth}
Let \(T\) be a t-norm on \(C_n\), and put \(e=n-1\). Write \(xy=T(x,y)\). For each \(x,y\in C_n\), we have \(xy\le xe=x\) by monotonicity. By commutativity,
\begin{equation}\label{eq:bound}
                  xy\le \min\{x,y\},\qquad 0x=0 .
\end{equation}
For \(n=1\), the identity and zero coincide and \(a_1=1\). For any \(n\), the only order-preserving bijection from \(C_n\) to itself is the identity. Thus \(a_n\) also counts isomorphism classes of the corresponding ordered monoids.

A \emph{distance monoid} is a commutative monoid with a compatible total order whose least element is the identity, denoted by 0 \cite[Definition~2.1.1]{conant}. For each \(m\ge0\), let \(\DM(m)\) be the number of distance monoids on the ordered set \(\{0,\ldots,m\}\). Let \(r(x)=m-x\) for each \(x\) in this set. Given a t-norm \(T\) on \(C_{m+1}\), define
\begin{equation}\label{eq:dual}
       x\oplus y=r\bigl(T(r(x),r(y))\bigr).
\end{equation}
Then \(\oplus\) is associative and commutative, since \(r\) is a bijection. The operation is nondecreasing in each argument, since \(r\) reverses the order of both inputs and the output. Also \(x\oplus0=x\). Conversely, the same construction gives a t-norm from a distance monoid. Since \(r(r(x))=x\) for each \(x\), the constructions are inverse to each other. Therefore \(\DM(m)=a_{m+1}\).

\begin{theorem}\label{th:growth}
For \(m\ge3\), let \(h=\lfloor m/3\rfloor\). Then
\begin{equation}\label{eq:growth}
 2^{h(h+1)/2}\ \le\ a_{m+1}\ \le\ \binom{2m+1}{m+1}^{m+1}.
\end{equation}
The lower bound holds even if every product of three elements below the identity is required to be zero.
\end{theorem}

\begin{proof}
For each \(1\le i\le h\), let \(b_i=m-h+i-1\). These are the \(h\) elements immediately below the identity \(m\). For each pair \(1\le i\le j\le h\), choose \(\epsilon_{ij}\in\{0,1\}\) and put \(\epsilon_{ji}=\epsilon_{ij}\). Define \(T\) by
\begin{align}
 T(x,m)&=T(m,x)=x,\nonumber\\
 T(b_i,b_j)&=i+j-2+\epsilon_{ij},\label{eq:bits}\\
 T(x,y)&=0 \quad\text{for all other pairs with }x,y<m.\nonumber
\end{align}
Each product of two elements below \(m\) lies in \(\{0,\ldots,2h-1\}\). Since \(3h\le m\), we have \(2h-1<b_1\).

The operation is commutative by construction. To check monotonicity, fix \(y<m\). If \(y<b_1\), then \(T(x,y)=0\) for each \(x<m\), and \(T(m,y)=y\). If \(y=b_j\), then \(T(x,y)=0\) for each \(x<b_1\). As \(i\) increases by one, the term \(i+j-2\) increases by one and \(\epsilon_{ij}\) decreases by at most one. Thus \(T(b_i,b_j)\) is nondecreasing in \(i\). Finally, \(T(b_h,b_j)<b_1\le T(m,b_j)\). For \(y=m\), the row is the identity map. Commutativity gives monotonicity in the second argument.

Let \(x,y,z<m\). Since both \(xy\) and \(yz\) lie below \(b_1\), the last rule in \eqref{eq:bits} gives \((xy)z=0=x(yz)\). If one of the three elements is the identity, the two products agree by the identity law. Thus each choice gives a t-norm. The entry \(T(b_i,b_j)\) determines \(\epsilon_{ij}\), so there are \(2^{h(h+1)/2}\) distinct tables.

For the upper bound, a row of any t-norm table is a weakly increasing sequence of \(m+1\) elements from \(m+1\) possible values. It is determined by the multiplicity of each value, so it has at most \(\binom{2m+1}{m+1}\) possibilities. Counting the \(m+1\) rows independently gives an upper bound, since a valid table must also satisfy the other axioms.
\end{proof}

\begin{corollary}\label{cor:disproof}
The unrestricted count satisfies \(\log a_n=\Theta(n^2)\). Moreover, \(\DM(m)/m^m\to\infty\). In particular, Conant's Conjecture 5.1.8(c) is false.
\end{corollary}
\begin{proof}
The logarithm of the lower bound in \eqref{eq:growth} is
\((\log 2)m^2/18+O(m)\). Also \(\binom{2m+1}{m+1}\le 2^{2m+1}\), so the logarithm of the upper bound is \(O(m^2)\). This gives \(\log a_n=\Theta(n^2)\), since \(n=m+1\). As \(\DM(m)=a_{m+1}\), we have \(\log(\DM(m)/m^m)=\log a_{m+1}-m\log m\), which tends to \(+\infty\).
\end{proof}

Conant's enumeration of finite distance magmas gives the sharper upper bound \(\DM(m)\le R(m)\), where
\[
 R(m)=\prod_{k=0}^{m-1}\frac{(3k+1)!}{(m+k)!}
\]
is the \(m\)-th Robbins number \cite[Corollary~5.1.5]{conant}. The same bound follows from the enumeration of commutative discrete conjunctions with greatest identity in \cite{alternating}. Indeed, reversing the order as in \eqref{eq:dual} identifies the two classes obtained by omitting associativity.

\begin{example}\label{ex:bits}
On \(C_7=\{0,\ldots,6\}\), the identity is 6, \(h=2\), and the selected elements are 4 and 5. The free part of the table is
\[
\begin{array}{c|cc}
 T & 4 & 5\\ \hline
 4 & \epsilon_{11} & 1+\epsilon_{12}\\
 5 & 1+\epsilon_{12} & 2+\epsilon_{22}
\end{array}
\]
Choose, for example, \((\epsilon_{11},\epsilon_{12},\epsilon_{22})=(1,0,1)\). Then \(5\cdot5=3\), and \(3\cdot5=0\). Thus \(5^3=0\) although \(5>0\). The power uses the operation in this table. Under order reversal, this example gives \(1\oplus1=6-T(5,5)=3\) and \(3\oplus1=6-T(3,5)=6\). Every choice of the three bits works, giving eight members of this family. The full count on seven elements is 451.
\end{example}

The \emph{Archimedean complexity} of a distance monoid is the least \(k\) such that, for each list \(r_0\le\cdots\le r_k\), deleting \(r_0\) leaves the sum unchanged \cite[Definition~3.7.1]{conant}. Assume that \(m\ge6\), and let \(\oplus\) be the operation obtained from \eqref{eq:bits} by order reversal. Every sum of three positive elements is \(m\). For a list of four elements, deleting the first leaves the sum unchanged if the first element is 0. If the first element is positive, the last three already sum to \(m\). Thus the complexity is at most three. On the other hand, \(T(m-1,m-1)=2h-2+\epsilon_{hh}>0\), so \(1\oplus1<m=1\oplus1\oplus1\). The deletion property for any \(k\le2\) would imply it for \(k=2\), by adding the remaining summands. Hence the complexity is three. It follows from \eqref{eq:growth} that the logarithm of the count of distance monoids with complexity three is also of order \(m^2\).

\section{An exact formula when triple products vanish}\label{sec:cubic}
For \(n\ge2\), let \(c=n-2\) be the greatest element below the identity, and let \(b_n\) be the number of t-norms with \(c^3=0\). For each \(x,y,z\le c\), monotonicity gives \(xyz\le c^3\). Thus \(c^3=0\) if and only if every product of three elements below the identity is zero.

Under order reversal, \(c^3=0\) is equivalent to \(1\oplus1\oplus1=n-1\). In particular, the dual monoid is Archimedean: for any two positive elements, repeated addition of the first reaches or exceeds the second. Conversely, in a finite Archimedean distance monoid with at least one positive element, the Archimedean complexity is the least \(k\) for which the sum of \(k\) copies of its least positive element equals the greatest element \cite[Proposition~3.7.19(b)]{conant}. Thus \(b_n\) counts the Archimedean distance monoids with \(n-1\) positive elements and Archimedean complexity at most three.

\begin{lemma}\label{lem:square}
Suppose \(c^3=0\), and put \(u=c^2\). If \(u=0\), all products below the identity vanish. If \(u>0\), then \(u<c\), and the whole table is determined by the square of entries whose two arguments lie in \(\{u+1,\ldots,c\}\). This square can be any symmetric, coordinatewise nondecreasing array in \(\{0,\ldots,u\}\) whose greatest entry is \(u\).
\end{lemma}
\begin{proof}
For each \(x,y\le c\), we have \(xy\le c^2=u\). Hence \(u=0\) forces all these products to be zero. Assume that \(u>0\). If \(u=c\), then \(c^3=c^2=c>0\), a contradiction. Since \(uc=0\), monotonicity gives \(xy=0\) whenever \(x\le u\) and \(y\le c\). By commutativity, the only entries that can be positive are those with both inputs in \(\{u+1,\ldots,c\}\). The greatest entry in this square is \(T(c,c)=u\).

Conversely, let an array with the stated properties be given. Put zero in every other cell with both inputs below the identity, and adjoin the identity row and column. This gives a symmetric table. The zero entries below the square are at most the entries in the square. Every entry in the square is at most \(u\), which is less than either of its inputs. These inequalities give monotonicity at the boundaries. For each \(x,y,z\le c\), we have \(xy,yz\le u\), so \((xy)z=0=x(yz)\). Triples containing the identity also associate. Hence the completed table defines a t-norm with \(c^3=0\).
\end{proof}

For \(d\ge1\) and \(b\ge0\), let \(P(d,b)\) be the number of symmetric \(d\)-by-\(d\) arrays with entries in \(\{0,\ldots,b\}\) that are nondecreasing in each coordinate. Reversing the order of the rows and columns gives symmetric plane partitions in a \(d\)-by-\(d\)-by-\(b\) box. The symmetric plane partition formula of Andrews and Macdonald \cite{andrews,macdonald} gives
\begin{equation}\label{eq:box}
             P(d,b)=\prod_{1\le i\le j\le d}
                  \frac{i+j+b-1}{i+j-1},\qquad P(d,0)=1 .
\end{equation}
See \cite{bressoud} for a shorter proof of the generating function and \cite[Eq.~26.12.5]{dlmf} for the resulting count.

\begin{theorem}\label{th:cubic}
For \(n\ge2\) and \(c=n-2\), with an empty sum equal to zero,
\begin{equation}\label{eq:cubic}
 b_n=1+\sum_{u=1}^{c-1}\bigl(P(c-u,u)-P(c-u,u-1)\bigr).
\end{equation}
\end{theorem}
\begin{proof}
There is one table with \(u=0\). For each \(1\le u<c\), Lemma~\ref{lem:square} gives an array of side \(c-u\) whose greatest entry is \(u\). There are \(P(c-u,u)\) arrays with entries at most \(u\), of which \(P(c-u,u-1)\) have entries at most \(u-1\). Thus the difference counts the tables with \(T(c,c)=u\). Summing over the possible values of \(u\) proves the formula.
\end{proof}

\begin{example}
On five elements \(c=3\). For \(u=1\) the free square has side two. Its three entries on and above the diagonal form a chain \(a\le b\le d\) of bits. The maximum must be 1, leaving \(001,011,111\). For \(u=2\) the square consists of one entry forced to be 2. Including the table with \(u=0\) gives \(b_5=1+3+1=5\). The other 17 of the 22 t-norms on five elements have \(c^3>0\).
\end{example}

\section{Adding one element below the identity}\label{sec:insert}
Assume that \(n\ge2\), and let \(S\) be the chain obtained from \(C_n\) by deleting the identity of a t-norm. By \eqref{eq:bound}, \(S\) is closed under multiplication. Conversely, let \(S\) be a nonempty finite chain with a commutative, associative and nondecreasing multiplication satisfying \(xy\le\min\{x,y\}\) for all \(x,y\in S\). Adjoining a new greatest element as identity gives a t-norm, since this inequality gives monotonicity at the identity.

Let \(\ell=\max S\), and let \(z\) be a new element above \(\ell\). We seek multiplications on \(S\cup\{z\}\) that extend the multiplication on \(S\) and satisfy the same conditions. Since a product with an input in \(S\) stays in \(S\), this is a one-element ideal extension of an ordered semigroup. General ideal extensions and their descriptions by translations are studied in \cite{hulin,ideal}. We give the conditions in this case so that we can use them in the recurrence.

The new entries are determined by the map \(f:S\to S\) with \(f(x)=zx\) and by \(t=z^2\). For each \(v\in S\), let \(L_v:S\to S\) be the translation given by \(L_v(x)=vx\). Write \(\id\) for the identity map of \(S\). Inequalities between maps are pointwise, and \(f^2=f\circ f\).

Let \(G(S)\) be the set of all nondecreasing maps \(f:S\to S\) satisfying
\begin{equation}\label{eq:action}
       L_\ell\le f\le\id,\qquad f(xy)=f(x)y \quad(x,y\in S).
\end{equation}
The inequalities give \(\ell x\le zx\le x\) for each \(x\in S\).

\begin{lemma}[One-element extension]\label{lem:extension}
The extensions of \(S\) are in bijection with the pairs \((f,t)\) for which \(f\in G(S)\), \(f(\ell)\le t\le z\), and
\begin{equation}\label{eq:square}
 f^2=
 \begin{cases}
 L_t,&t\in S,\\
 f,&t=z .
 \end{cases}
\end{equation}
\end{lemma}
\begin{proof}
Assume that an extension is given. Monotonicity gives \(f(\ell)\le t\le z\) and \(L_\ell\le f\). The product bound gives \(f\le\id\). For each \(x,y\in S\), associativity gives \(f(xy)=f(x)y=xf(y)\). For each \(x\in S\), we have \(f(f(x))=(z^2)x\), which is \(L_t(x)\) if \(t\in S\) and \(f(x)\) if \(t=z\).

Conversely, let \((f,t)\) satisfy the stated conditions. Define \(zx=xz=f(x)\) for each \(x\in S\) and \(zz=t\). The bound \(L_\ell\le f\) gives monotonicity from \(\ell\) to \(z\) at each input in \(S\). Since \(f\) is nondecreasing and \(f(\ell)\le t\), the row at \(z\) is also nondecreasing. The product bound follows from \(f\le\id\) and \(t\le z\). Associativity on \(S\) holds by assumption. Equations~\eqref{eq:action} and~\eqref{eq:square} give associativity for triples with one and two copies of \(z\), respectively. With three copies it follows from commutativity. The resulting multiplication determines \((f,t)\) by its row at \(z\).
\end{proof}

\begin{example}\label{ex:extension}
Take \(S=\{0,1\}\) with \(1^2=0\), and add \(z=2\). Here \(L_1\) is the zero map. There are two maps in \(G(S)\), the zero map and the identity. If \(f=0\), all three squares \(t=0,1,2\) satisfy \eqref{eq:square}. If \(f=\id\), the only choice is \(t=2\), because both old translations are zero. This parent has four extensions. For the other parent, with \(1^2=1\), one has \(L_1=\id\). Now \(f=\id\) is forced and \(t=1,2\) both work. The two parents give \(a_4=4+2=6\).
\end{example}

\section{A recurrence for the unrestricted count}\label{sec:state}
We assign to each table a record of its extension data, which we call its \emph{state}. We show that the state determines the possible extensions and the state of each of them.

\subsection{Information retained from an old table}
Let \(S\) and \(\ell\) be as in Section~\ref{sec:insert}. Put \(p=\ell^2\) and let \(W=\{x\in S:p\le x\le\ell\}\). For each pair \((f,t)\) in Lemma~\ref{lem:extension}, we have \(t\ge f(\ell)\ge L_\ell(\ell)=p\). Thus if \(t\in S\), then \(t\in W\).

For each \(g\in G(S)\), list its values on the elements of \(S\) in increasing order of the inputs. Give the maps indices in lexicographic order of the resulting lists. The state consists of three records.
\begin{enumerate}[label=\arabic*.]
\item Record the size of \(W\) and, for each indexed map \(g\), its values on \(W\). Label the elements of \(W\) by \(0,\ldots,|W|-1\) in increasing order. If the recorded values include \(q\) distinct elements below \(W\), label these elements by \(-q,\ldots,-1\) in increasing order.
\item For each ordered pair \(g,h\in G(S)\), record whether \(g\le h\) on \(S\).
\item For each pair \(g,h\in G(S)\), record whether \(g\circ h=h\circ g\) on \(S\). If they commute, record the index of their composite whenever it belongs to \(G(S)\). Also record the set of all \(v\in W\) for which this composite equals \(L_v\). Distinct elements may give the same translation.
\end{enumerate}
Two maps with the same restriction to \(W\) keep their distinct indices. Two tables have the same state if their three records agree, including the index order.

\begin{theorem}\label{th:state}
Let \(s,r\) be states. The number of one-element extensions with state \(r\) of a table with state \(s\) depends only on \(s,r\). Denote this number by \(K(s,r)\). For each \(n\ge2\), let \(w_n(s)\) be the number of t-norms on \(C_n\) whose table after deleting the identity has state \(s\). Then
\begin{equation}\label{eq:state}
   w_{n+1}(r)=\sum_s w_n(s)K(s,r),\qquad a_n=\sum_s w_n(s).
\end{equation}
At \(n=2\), the one-element chain \(S=\{0\}\) gives the only state, with weight 1.
\end{theorem}
\begin{proof}
\emph{Extensions of \(S\).} For each \(f\in G(S)\), record 1 gives \(f(\ell)\). Record 3 for \((f,f)\) gives the elements \(t\in W\) satisfying \(f^2=L_t\) and tells us whether \(f^2=f\). Thus the state determines the pairs \((f,t)\) in Lemma~\ref{lem:extension}. Fix such a pair and write \(S'=S\cup\{z\}\).

\emph{Maps on \(S'\).} Let \(g'\in G(S')\), and put \(g=g'|_S\) and \(b=g'(z)\). For each \(x\in S\), we have \(g'(x)\le x\), so \(g\) takes values in \(S\). Let \(L'_v\) denote translation by \(v\) on \(S'\). Since \(g'\ge L'_z\), we have \(g\ge f\ge L_\ell\). Applying \eqref{eq:action} on \(S\) gives \(g\in G(S)\). Monotonicity and the bounds on \(g'\) give
\begin{equation}\label{eq:lift-bounds}
                  g\ge f,\qquad \max\{t,g(\ell)\}\le b\le z.
\end{equation}

For each \(x\in S\), apply the identity in \eqref{eq:action} to \((x,z)\) and \((z,x)\). This gives
\[
              g(f(x))=f(g(x))=bx .
\]
Thus \(g\circ f=f\circ g=L_b\) when \(b\in S\), and \(g\circ f=f\circ g=f\) when \(b=z\). At \((z,z)\) the identity is \(g'(t)=bz\), where
\[
  g'(t)=\begin{cases}g(t)&t\in S,\\ b&t=z,\end{cases}
  \qquad
  bz=\begin{cases} f(b)&b\in S,\\ t&b=z.\end{cases}
\]
Conversely, let \(g\in G(S)\) and let \(b\) satisfy \eqref{eq:lift-bounds} and these identities. Then the extension of \(g\) with value \(b\) at \(z\) belongs to \(G(S')\), since the conditions check every pair in \(S'\). If \(t\in S\) then \(t\in W\), and if \(b\in S\) then \(b\in W\) by \(b\ge t\ge p\). Hence all the tests use only the old records.

\emph{The state of \(S'\).} The new interval is \(W'=[t,z]\) in \(S'\). For an extension \((g,b)\) of a map \(g\), the values on \(W'\cap S\) come from the old record, and the value at \(z\) is \(b\). Relabeling the outputs as in record 1 gives the new record 1. The lexicographic order lists these maps first by the index of \(g\) and then by \(b\), since \(z\) is the last input. To compare two maps pointwise, compare their restrictions to \(S\) using the old record 2, and compare their values at \(z\). This gives the new record 2.

For record 3, let \(g'=(g,b)\) and \(h'=(h,d)\) be two maps on \(S'\). Their composites restrict to \(g\circ h\) and \(h\circ g\) on \(S\), and their values at \(z\) are \(g'(d)\) and \(h'(b)\). They commute if and only if the restrictions agree and the values at \(z\) agree. In this case, the new composite equals a map in \(G(S')\) exactly when the restriction and the value at \(z\) agree with those of that map. For each \(v\in W'\cap S\), the translation \(L'_v\) restricts to \(L_v\) and has value \(f(v)\) at \(z\). Also \(L'_z\) restricts to \(f\) and has value \(t\) at \(z\). Thus the old records and the pair \((f,t)\) suffice for each comparison. For outputs below \(W\), the comparisons use only equality and order, which the labels preserve.

Thus the old state determines the state of the extension for each admissible pair. Each pair that gives state \(r\) contributes one to \(K(s,r)\). Deleting the greatest element below the identity recovers a unique table on \(C_n\) after relabeling in chain order. Summing over all such tables gives \eqref{eq:state}.
\end{proof}

\begin{example}\label{ex:states}
A t-norm on four elements is determined by its three entries \((1^2,1\cdot2,2^2)\). The six tables of Example~\ref{ex:extension} fall into five states. Their weights and extension counts are shown below.
\begin{center}\begin{tabular}{@{}lrr@{}}
\toprule
Old triples in one state & Tables & Extensions per table\\
\midrule
\((0,0,0)\)&1&9\\
\((0,0,1)\)&1&2\\
\((0,0,2)\)&1&3\\
\((0,1,2),\ (1,1,2)\)&2&2\\
\((1,1,1)\)&1&4\\\bottomrule
\end{tabular}\end{center}

\noindent In the two tables belonging to the state of weight two, the element 2 acts as the identity on \(S=\{0,1,2\}\). Hence \(G(S)=\{\id\}\), \(W=\{2\}\) and \(L_2=\id\), which determine the same three records. The weighted sum is \(9+2+3+2\cdot2+4=22=a_5\).
\end{example}

The map list of a single state can grow exponentially with the chain size. Assume that every product on \(S\) is zero. Then each nondecreasing map \(g\le\id\) belongs to \(G(S)\), since \(g(0)=0\) and \(L_\ell\) is the zero map. For each subset \(D\subseteq S\) containing 0, put \(g(x)=\max\{d\in D:d\le x\}\). This map is nondecreasing, satisfies \(g\le\id\), and has fixed point set \(D\). Thus \(G(S)\) has at least \(2^{|S|-1}\) elements.

\section{Computing the unrestricted count}\label{sec:computation}
We computed the state distribution through nine elements. There are 115 states on seven elements, 437 states on eight elements and 1,791 states on nine elements. Applying the recurrence for one and two more insertions gives \(a_{10}=86{,}417\) and \(a_{11}=590{,}489\). To compute \(a_{15}\), we used Lemma~\ref{lem:extension} directly.

Assume that the old chain is \(\{0,\ldots,h-1\}\), and let \(h\) be the element to insert. We assign the values of \(f(x)=hx\) successively. For each partial assignment, let \(D\) be the set of values for \(t=h^2\) that satisfy the tests already made. Initially \(f(0)=0\) and \(D=\{(h-1)^2,\ldots,h\}\), where \((h-1)^2\) is evaluated in the old table. Monotonicity gives the lower bound on \(t\).

For \(x=1,\ldots,h-1\), in order, extend each surviving branch as follows.
\begin{enumerate}
\item Try every \(v=f(x)\) in the interval
\[
       \max\{f(x-1),(h-1)x\}\ \le v\le x .
\]
Here \((h-1)x\) denotes the product of \(h-1\) and \(x\) in the old table. These bounds ensure monotonicity in both coordinates and the inequality \(hx\le x\).
\item Require \(f(xy)=vy\) for every old \(y\). Every old product \(xy\le x\). Thus its value under \(f\) is already available, including the newly chosen value \(v\) if \(xy=x\).
\item Keep only the \(t\in D\) with \(t\ge v\) that satisfy
\[
 f(v)=
 \begin{cases}
 tx,&t<h,\\
 v,&t=h .
 \end{cases}
\]
The left side is available since \(v\le x\). If the remaining set is empty, discard the branch. Otherwise continue to the next \(x\) with this smaller set.
\end{enumerate}
When the row is complete, each \(t\in D\) gives one extension. If \(h\) is the greatest element below the identity of the target chain, we add \(|D|\) to the count. Otherwise we continue the search from each of these extensions. For \(h=1\), there are no positive old elements to check, and \(t=0,1\) are both allowed. The first two steps check \eqref{eq:action}. The last step checks the bounds on \(t\) and \eqref{eq:square}. By Lemma~\ref{lem:extension} and the uniqueness of the smaller table, the search counts each table exactly once.

\begin{table}[htbp]\centering
\caption{Counts on a chain of \(n\) elements. The column headed \(c^3=0\) uses \eqref{eq:cubic}, with \(c=n-2\). Dilker computed \(a_{16}\) and the Archimedean counts for \(n=14,15,16\) \cite{dilker}. The earlier Archimedean counts are from OEIS A253948 \cite{oeis-arch}.}\label{tab:counts}
\begin{tabular}{@{}rrrrr@{}}
\toprule
\(n\) & All t-norms \(a_n\) & \(c^3=0\) & \(c^3>0\) & Archimedean\\ \midrule
2 & \(1\) & \(1\) & \(0\) & \(1\) \\
3 & \(2\) & \(1\) & \(1\) & \(1\) \\
4 & \(6\) & \(2\) & \(4\) & \(2\) \\
5 & \(22\) & \(5\) & \(17\) & \(6\) \\
6 & \(94\) & \(15\) & \(79\) & \(22\) \\
7 & \(451\) & \(54\) & \(397\) & \(95\) \\
8 & \(2{,}386\) & \(235\) & \(2{,}151\) & \(471\) \\
9 & \(13{,}775\) & \(1{,}244\) & \(12{,}531\) & \(2{,}670\) \\
10 & \(86{,}417\) & \(8{,}049\) & \(78{,}368\) & \(17{,}387\) \\
11 & \(590{,}489\) & \(63{,}876\) & \(526{,}613\) & \(131{,}753\) \\
12 & \(4{,}446{,}029\) & \(623{,}254\) & \(3{,}822{,}775\) & \(1{,}184{,}059\) \\
13 & \(37{,}869{,}449\) & \(7{,}490{,}413\) & \(30{,}379{,}036\) & \(12{,}896{,}589\) \\
14 & \(382{,}549{,}464\) & \(111{,}027{,}188\) & \(271{,}522{,}276\) & \(173{,}547{,}360\) \\
15 & \(4{,}893{,}978{,}080\) & \(2{,}031{,}721{,}063\) & \(2{,}862{,}257{,}017\) & \(2{,}921{,}103{,}455\) \\
16 & \(83{,}970{,}089{,}829\) & \(45{,}934{,}528{,}103\) & \(38{,}035{,}561{,}726\) & \(61{,}766{,}590{,}157\) \\
\bottomrule
\end{tabular}
\end{table}

Three implementations of Lemma~\ref{lem:extension} give the same value of \(a_{15}\). The first stores the inverse images of translations as bit sets. The second checks compositions on the part of the row already assigned. The third uses the full old row in step 2. A version of the third program counts the tables with \(c^3=0\) during the same search. For \(t<c\) we have \(c^3=f(t)\), and for \(t=c\) we have \(c^3=c\). The direct count gives \(2{,}031{,}721{,}063\) tables with \(c^3=0\), in agreement with \eqref{eq:cubic}. It also gives \(2{,}862{,}257{,}017\) tables with \(c^3>0\).

The unrestricted entries through fourteen elements agree with \cite[Table~1]{card} and with the corresponding terms of OEIS sequence A030453 \cite{oeis}. The entry at fifteen elements corresponds to fourteen positive elements under the distance-monoid convention. The supplement contains the programs, their outputs and the commands for reproducing the checks.

Dilker \cite{dilker} used Lemma~\ref{lem:extension} to compute \(a_{16}\). He also counted the Archimedean t-norms for \(n=14,15,16\). Here a t-norm is Archimedean if its only idempotents are \(0\) and \(n-1\). We compiled and ran Dilker's code from source and reproduced these counts. For \(n=16\), the counts in all eight parts of the new run agree with the archived results. The run gives \(b_{16}=45{,}934{,}528{,}103\), which also follows from \eqref{eq:cubic}.

\section{The exact growth rate and further questions}\label{sec:questions}
In the first version of this paper, we asked whether \(n^{-2}\log a_n\) converges. He \cite[Theorem~1 and Proposition~3]{he} proved that
\[
 \lim_{n\to\infty}\frac{\log a_n}{n^2}
 =\lim_{n\to\infty}\frac{\log b_n}{n^2}
 =C_*\approx 0.1070796073.
\]
He used \eqref{eq:cubic} to obtain the lower bound for \(a_n\). For the upper bound, he counted the possible products of pairs of generators and showed that the rest of the table can be recovered using additional data whose size is subquadratic.

He also gave a direct proof of Conant's Conjecture~5.1.8(a) \cite{conant} by counting extensions according to the square of the inserted element. He showed that \(\DM(m)/R(m)=O(e^{-\gamma m})\) for some constant \(\gamma>0\) \cite[Theorem~1]{he-density}. The denominator \(R(m)\) counts all distance magmas on the chain, and the numerator counts those that are associative.

The exact growth rate gives a sharper estimate for this ratio. He \cite{he} expresses \(C_*\) as the maximum over \(0\le\theta\le1\) of
\[
 \frac12\int_0^{1-\theta}\int_0^{1-\theta}
    \log\!\left(1+\frac{\theta}{x+y}\right)\,dx\,dy.
\]
For \(L>0\), the integral of \(1/(x+y)\) over \([0,L]^2\) is \(2L\log 2\). Using \(\log(1+t)\le t\) for \(t\ge0\), we obtain the upper bound \(\theta(1-\theta)\log 2\). Thus \(C_*\le (\log 2)/4\). On the other hand, \(m^{-2}\log R(m)\) tends to \(\log\sqrt{27/16}>(\log 2)/4\) \cite[p.~137]{conant}. Since \(\DM(m)=a_{m+1}\), we have
\[
 \lim_{m\to\infty}\frac{1}{m^2}\log\!\left(\frac{\DM(m)}{R(m)}\right)
 = C_* - \log\sqrt{27/16}<0.
\]

The common logarithmic growth rate gives \(\log(b_n/a_n)=o(n^2)\). Does the proportion \(b_n/a_n\) converge? If so, what is its limit? At \(n=16\) the proportion is about \(54.70\%\).

The first version also asked for a smaller record that determines the transitions in Section~\ref{sec:state}. For a parent with \(s\) elements after removing the identity, He \cite[Theorems~1 and~2]{he-transition} gives a record of \(O(s^3\log(s+1))\) bits. The record determines all legal insertions of Lemma~\ref{lem:extension} and the number of insertions leading to each successor state in the recurrence of Theorem~\ref{th:state}. It can be built from the parent table and updated for a given legal insertion in polynomial time in \(s\). The procedure still enumerates the legal insertions to compute the multiplicities. Is there an algorithm that computes \(a_n\) in time polynomial in \(n\)?

\section*{Use of generative AI}

Under the authors' direction and supervision, OpenAI's ChatGPT was used
in parts of the development and verification of the arguments and in the
preparation of this manuscript. The authors take responsibility for the
contents of the manuscript.

\appendix
\section{A finite binomial sum in the chain size}\label{app:ie}
We give an inclusion--exclusion formula for \(a_n\) in terms of \(n\).

Fix \(n\ge2\) and set \(c=n-2\). Write \(u_{ij}=T(i,j)\) for \(1\le i\le j\le c\). These are all the entries still to be filled after imposing symmetry, the identity rule and absorption of zero. Start with fillings for which each row \((u_{ij})_{j=i}^c\) is weakly increasing and has values in \(\{0,\ldots,i\}\). A \emph{prescription} assigns a specified value to one or more cells. A filling contains a prescription when it agrees with every specified value.

Let \(\mathcal B\) be the set of forbidden prescriptions. For each \(1\le i<j\le c\) and each pair of allowed values \(a>b\), put the prescription \(u_{ij}=a,\ u_{i+1,j}=b\) in \(\mathcal B\). These prescriptions detect decreases in columns. To detect failures of associativity, consider
\[
 xy=p,\qquad yz=q,\qquad pz=r,\qquad xq=s,\qquad r\ne s.
\]
For each \(x,y,z\in\{1,\ldots,c\}\), take all \(p,q,r,s\) in \(C_n\) that satisfy the product bounds in \eqref{eq:bound} for the indicated pairs. In each equation, put the smaller input first to locate the corresponding cell. An assignment to a fixed cell must agree with its fixed value. Keep each consistent set of assignments to free cells as one member of \(\mathcal B\). A filling avoids the column prescriptions if and only if its columns are nondecreasing. Symmetry then gives monotonicity in both arguments on the full square. A filling avoids the remaining prescriptions if and only if all triples of elements in \(\{1,\ldots,c\}\) associate. Triples containing zero or the identity associate by their defining laws.

For \(E\subseteq\mathcal B\), take the union \(U_E\) of its assignments. Set \(W(U_E)=0\) if assignments conflict or decrease along a row. Otherwise, in row \(i\), record each fixed cell as a pair \((j,v)\) of column and value. Add the artificial endpoints \((i-1,0)\) and \((c+1,i)\). For consecutive recorded pairs \((j,v),(j',v')\) put \(g=j'-j-1\) and \(d=v'-v\).
\begin{proposition}
With an empty product interpreted as 1, the unrestricted count is
\[
  a_n=\sum_{E\subseteq\mathcal B}(-1)^{|E|}W(U_E),\qquad
  W(U_E)=\prod_{\text{all row gaps}}\binom{g+d}{g}
\]
in the consistent case. Also \(a_1=1\).
\end{proposition}
\begin{proof}
In one gap, the \(g\) free entries form a weakly increasing sequence with \(d+1\) possible values. Choosing their multiplicities gives \(\binom{g+d}{g}\) possibilities. Different gaps and different rows can be filled independently at this stage. Thus \(W(U_E)\) counts all initial fillings that contain the prescriptions in \(E\). Inclusion--exclusion over the forbidden prescriptions gives the result.
\end{proof}
For \(n=4\), the free cells are \(u_{11},u_{12},u_{22}\). There are nine initial fillings. Two violate \(u_{12}\le u_{22}\). Among the remaining seven, only \((0,1,1)\) fails associativity. It gives \((1\cdot2)\cdot2=1\) and \(1\cdot(2\cdot2)=0\), leaving six tables.

\section{A separate check by cutting the chain}\label{app:cut}
Fix \(2\le k\le n-2\), and let \(I=\{0,\ldots,k-1\}\). By \eqref{eq:bound}, every product with an input in \(I\) lies in \(I\), so \(I\) is an ideal. Let \(Q\) be the Rees quotient obtained by identifying all elements of \(I\) with zero and keeping each element of \(C_n\setminus I\) in its own class \cite{rees}. The quotient map is nondecreasing, and \(Q\) is a t-norm table on \(n-k+1\) elements. Let \(A\) be the restriction of the multiplication to \(I\). Adjoining a new greatest element as identity gives a t-norm on \(k+1\) elements.

For each \(k\le j\le n-2\), let \(f_j:I\to I\) be the map given by \(f_j(x)=jx\). Let \(f\) denote the family of these maps. The data \(A,Q,f\) determine all cells except those for which both inputs lie in \(\{k,\ldots,n-2\}\) and their product in \(Q\) is zero. For each such pair \(i\le j\), let \(v_{ij}\in I\) be its product in \(C_n\). For example, let \(n=5\) and \(I=\{0,1\}\). Assume that the product on \(I\) is zero, that \(f_2=f_3=0\), and that all products of the images of 2 and 3 are zero in \(Q\). Then monotonicity gives \(0\le v_{22}\le v_{23}\le v_{33}\le1\). Each of the four choices satisfying these inequalities gives a completion, since all triple products below the identity are zero.

Let \(v\) denote the tuple of the entries \(v_{ij}\). Define \(\Phi_{A,Q}(f,v)\) to be 1 if the completed table satisfies the t-norm axioms and 0 otherwise. For fixed \(A,Q,f\), the number of completions is
\[
                   H_{A,Q}(f)=\sum_v \Phi_{A,Q}(f,v).
\]
Let \(M_j\) be the number of triples \((A,Q,f)\) for which \(H_{A,Q}(f)=j\). Every t-norm has exactly one such triple and one assignment to its remaining cells. Therefore \(a_n=\sum_{j\ge1}jM_j\).

Two implementations compute \((M_j)_{j\ge1}\). The first uses a decision diagram with finite domains for the variables and integer values at the terminal nodes, as in the algebraic decision diagram method \cite{bahar}. Each branch assigns a value to a variable. Nodes that represent the same function of the remaining variables at a given level are shared. Summing over the variables \(v_{ij}\) gives \(H_{A,Q}(f)\) for each \(f\). A variable omitted along a path contributes a factor equal to its domain size when summing over its possible values. The second implementation builds full tables, groups them by \((A,Q,f)\), and counts the size of each group. For \(n=12\) and \(k=5\), the methods agree at all 515 values of \(j\) with \(M_j>0\). There are \(1{,}633{,}725\) triples \((A,Q,f)\) with at least one completion, of which \(1{,}258{,}766\) have exactly one. The sum \(\sum_{j\ge1}jM_j\) is \(4{,}446{,}029\).

\end{document}